\documentclass[a4paper,11pt]{article}
\usepackage[margin=24mm,headheight=14pt,footskip=12mm]{geometry}
\usepackage[T1]{fontenc}
\usepackage{lmodern}
\usepackage{amsmath,amssymb,amsthm}
\usepackage{xcolor,microtype,needspace}
\usepackage[hidelinks]{hyperref}
\usepackage{bookmark}
\hypersetup{pdftitle={Ramsey number ratios under vertex deletion},
            pdfauthor={Jialin Li and Shuchao Li}}
\newif\ifshowchanges
\showchangesfalse
\definecolor{revisionblue}{RGB}{0,51,178}
\newcommand{\rev}[1]{{\ifshowchanges\color{revisionblue}\fi#1}}
\newenvironment{revision}{\ifshowchanges\color{revisionblue}\fi}{}
\DeclareMathOperator{\degen}{degen}
\newcommand{\fconn}{f_{\mathrm{conn}}}
\numberwithin{equation}{section}
\newtheorem{theorem}{Theorem}[section]
\newtheorem{lemma}[theorem]{Lemma}
\newtheorem{proposition}[theorem]{Proposition}
\newtheorem{corollary}[theorem]{Corollary}
\newtheorem{conj}{Conjecture}

\allowdisplaybreaks[1]
\hypersetup{
    colorlinks=true,
    linkcolor=blue,
    citecolor=red,
    urlcolor=magenta,
}
\title{\bfseries\LARGE Ramsey number ratios under vertex deletion}
\author{Jialin Li\textsuperscript{1}\qquad
Shuchao Li\textsuperscript{1,2,}\thanks{Corresponding author.
Email address \href{mailto:lscmath@ccnu.edu.cn}{\texttt{lscmath@ccnu.edu.cn}}.}}
\date{\small
  \textsuperscript{1}School of Mathematics and Statistics, and Hubei Key Lab--Math. Sci.,\\
Central China Normal University, Wuhan 430079, China\\[4pt]
  \textsuperscript{2}Key Laboratory of Nonlinear Analysis \& Applications (Ministry of Education),\\
Central China Normal University, Wuhan 430079, China\\[9pt]
  \today}
\begin{document}
\maketitle
\vspace{-1.0em}
\begin{abstract}
How much can deleting a vertex decrease the two-colour Ramsey number
of a graph? Let $f(n)$ be the largest ratio $r(G)/r(G-v)$ over all
graphs $G$ on $n+1$ vertices and all choices of $v$.
\rev{Conlon, Fox and Sudakov conjectured that $f(n)$ is bounded.
Wigderson disproved their conjecture by showing that $f(n)=\Omega(\log n)$.
He conjectured that $f(n)$ grows at least polynomially and that the
ratio is unbounded even when $G-v$ is connected.}

In this paper, we prove that $f(n)=O(\log n\,\log\log n)$, which
disproves Wigderson's first conjecture. Together with his logarithmic
lower bound, this determines $f(n)$ up to a factor of
$O(\log\log n)$. \rev{We confirm his second conjecture by constructing,
for every sufficiently large $n$, a connected $n$-vertex graph $H$
with $r(H)=\Theta(n\log n)$ for which adjoining a universal vertex
increases the Ramsey number by a factor of at least}
\begin{revision}
\[
 c\,\frac{\log n}{(\log\log n)^2\log\log\log n},
\]
where $c>0$ is absolute. The maximum degree of $H$ exceeds its
degeneracy by exactly one.
\end{revision}

\rev{\textbf{2020 Mathematics Subject Classification.}} 05C55, 05D10.
\end{abstract}

\section{Introduction}\label{sec:intro}
\rev{All graphs are finite, simple and undirected. Copies of graphs need
not be induced.} Throughout, all logarithms are to base~$2$.
For a graph $G$, let $r(G)$ denote its two-colour Ramsey number,
that is, the least integer $N$ such that every red--blue edge-colouring
of $K_N$ contains a monochromatic copy of $G$. Deleting a vertex $v$
from $G$ can decrease its Ramsey number. How large can the ratio
$r(G)/r(G-v)$ be?

This question arose in the work of Conlon, Fox and Sudakov~\cite{cfs}
on the concentration of the Ramsey number of the random graph $G(n,p)$.
To see their motivation, consider two graphs on the same vertex set that
differ only in the edges incident with a single vertex $v$. The two graphs coincide after $v$ is deleted. Thus, if the deletion
ratio were uniformly bounded by $C$, altering the neighbourhood of $v$
would change $\log r(G)$ by at most $\log C$. Conlon, Fox and
Sudakov conjectured that there is an absolute constant $C$ such that
$r(G)\le C\,r(G-v)$ for every \rev{graph $G$ of order at least two} and every
$v\in V(G)$ \cite[Conjecture~5.1]{cfs}.
\rev{For an $(n+1)$-vertex graph they proved the bound $2n$ on the
ratio and, when the edge density is at least $p>0$, a bound depending
only on $p$ \cite[Lemmas~5.2 and~5.5]{cfs}.}

Wigderson~\cite[Theorem~1.2]{wig} disproved the conjecture of Conlon,
Fox and Sudakov by
constructing, for every $n\ge16$, an $(n+1)$-vertex graph $G$ with a
universal vertex $v$ such that $r(G)>\tfrac13 n\log n$ and
$r(G-v)=n$.

\rev{For $n\ge1$, define}
\[
  f(n)=\max_{\substack{|V(G)|=n+1\\ v\in V(G)}}
       \frac{r(G)}{r(G-v)}.
\]
\rev{For a graph $H$, write $H^+$ for the \emph{cone} over $H$, obtained
by adjoining a new vertex adjacent to every vertex of $H$. We call the
new vertex the \emph{apex}. Since $G$ is a spanning subgraph of $(G-v)^+$
and every cone can be paired with its apex,}
\begin{revision}
\[
 f(n)=\max_{|V(H)|=n}\frac{r(H^+)}{r(H)}.
\]
Write $\fconn(n)$ for the same maximum restricted to connected
graphs $H$. Thus $\fconn(n)$ is the largest deletion ratio among
pairs $(G,v)$ for which $G-v$ is connected.
\end{revision}
\rev{Wigderson's construction and his general upper bound
\cite[Theorems~1.2 and~1.3]{wig} give}
\begin{revision}
\[
 c\log n\le f(n)\le C\sqrt{n\log n}
\]
for absolute constants $c,C>0$ and all sufficiently large $n$.
He conjectured that the lower bound could be improved to a power of $n$.
\end{revision}
\begin{conj}[{Wigderson~\cite[Conjecture~6.1]{wig}}]
\label{conj:polynomial}
There exists a constant $a>0$ such that $f(n)\ge n^a$ for all
sufficiently large $n$.
\end{conj}

In Wigderson's lower-bound construction, $G-v$ consists of a clique and
isolated vertices. This led him to ask whether the ratio $r(G)/r(G-v)$ could still
be arbitrarily large if the remaining graph were required to be
connected. \rev{We state his conjecture in an equivalent quantified form.}

\begin{conj}[{Wigderson~\cite[Conjecture~6.2]{wig}}]
\label{conj:connected}
For every $M>0$, there exist a graph $G$ and a vertex $v\in V(G)$
such that $G-v$ is connected and
$r(G)/r(G-v)>M$.
\end{conj}

\begin{revision}
The usual Tur\'an colouring explains the role of connectivity.
Suppose that $H$ is connected, $|V(H)|=n$ and $\chi(H)=s\ge2$.
Take $s-1$ disjoint red cliques of order $n-1$ and colour all edges
between them blue. A red copy of $H$ would have to lie in one clique,
and the blue graph is $(s-1)$-colourable. Thus
$r(H)>(s-1)(n-1)$.
The same construction for $H^+$, with $\chi(H^+)=s+1$, gives
$r(H^+)>sn$. Since $sn\le4(s-1)(n-1)$, this lower bound
for $r(H^+)$ cannot by itself yield an unbounded ratio.

Our first theorem improves the upper bound for arbitrary graphs.
\end{revision}
\begin{theorem}\label{thm:upper}
There is an absolute constant $C>0$ such that, for every sufficiently
large integer $n$,
\begin{equation}
 f(n)\le C\log n\,\log\log n.\label{eq:upper}
\end{equation}
\end{theorem}

Theorem~\ref{thm:upper} disproves Conjecture~\ref{conj:polynomial},
since $\log n\,\log\log n=o(n^a)$ for every fixed $a>0$.
Together with Wigderson's logarithmic lower bound, it determines
$f(n)$ up to a factor of $O(\log\log n)$.

\rev{Our second result gives a quantitative answer to
Conjecture~\ref{conj:connected}. Write $\Delta(H)$ for the maximum
degree of $H$ and $\degen(H)$ for its degeneracy, the largest minimum
degree among its nonempty subgraphs.}

\begin{theorem}\label{thm:main}
\begin{revision}
There are absolute constants $c,C>0$ such that, for every sufficiently
large integer $n$, there is a connected $n$-vertex graph $H$ with
$\Delta(H)=\degen(H)+1$ such that
\begin{equation}\label{eq:main}
 cn\log n\le r(H)\le Cn\log n
 \qquad\text{and}\qquad
 \frac{r(H^+)}{r(H)}
 \ge c\,\frac{\log n}{(\log\log n)^2\log\log\log n}.
\end{equation}
\end{revision}
\end{theorem}

\begin{revision}
Taking $G=H^+$ and letting $v$ be its apex gives $G-v=H$.
The lower bound on the ratio in~\eqref{eq:main} tends to infinity,
proving Conjecture~\ref{conj:connected}. In fact, since
$\fconn(n)\le f(n)$, the two theorems together give
$\fconn(n)=(\log n)^{1+o(1)}$.
\end{revision}

\begin{revision}
\medskip
\noindent\textbf{Proof ideas and related work.}
Let $H=G-v$, $d=\degen(H)$ and $q=r(G)/r(H)$.
Wigderson's balance estimate~\cite{wig} implies that if $q$ is large,
every Ramsey colouring for $G$ has a colour of density $O(1/q)$.
Dragani\'c and Sudakov~\cite[Theorems~1.6 and~1.10]{ds} used counts
of ordered cliques to embed graphs of bounded maximum degree in such
colourings. Since the cone over an $n$-vertex graph has maximum degree $n$,
we need a bound that allows vertices of high degree.

We partition $G$ into $O(\log n)$ layers as in Lee~\cite{lee}, with
each vertex having $O(d+1)$ neighbours in its own and earlier layers.
We then assign a separate segment of an ordered clique to each layer.
For $d\ge1$, comparing the resulting clique count with the count
forced by the sparse colour gives
\[
 \frac d2\le \log(r(G)-1)
 \le C'\!\left(\log n+d\log n\,\frac{\log q}{q}\right)
 \qquad(q\ge64).
\]
Here $C'$ is an absolute constant. When $d$ is large compared with $\log n$, this forces
$q/\log q=O(\log n)$. For smaller positive $d$, Wigderson's bound $q\le4d$
suffices. Chen and Lin~\cite[Theorem~1.4]{cl} recently proved
$r(F)\le 2^{O(b\ell)}|V(F)|$ for $b$-degenerate, $\ell$-colourable
graphs ($b\ge1$, $\ell\ge2$). In our argument the additional factor
$(\log q)/q$ comes from applying the Erd\H{o}s--Szemer\'edi theorem
to the sparse colour.

Pavez-Sign\'e, Piga and Sanhueza-Matamala~\cite{pps} constructed
connected graphs with prescribed orders of growth of their Ramsey
numbers, and Ahme and Scott~\cite{ahme-scott} obtained such graphs
with arbitrarily large fixed connectivity. In our setting we must control
the Ramsey numbers of two related graphs simultaneously. We attach
a clique of order $\Theta(\log n)$ at a leaf of a subdivided graph.
We choose the length of the replacement paths before seeing the
colouring. A density estimate for this prescribed length allows us
to match the Tur\'an lower bound for $r(H)$ up to a constant factor. To bound $r(H^+)$ from below, we use a blow-up of
a triangle-free graph. The attached clique excludes a blue cone, while
the survival of a large component after vertex deletions excludes a
red cone. For the related vertex-deletion problem for chromatic
Ramsey numbers, see Axenovich, Gaa and Liu~\cite{agl}.

\medskip
\noindent\textbf{Organization of this work.} Section~\ref{sec:prelim} collects the estimates we need.
Sections~\ref{sec:count} and~\ref{sec:main} prove
Theorems~\ref{thm:upper} and~\ref{thm:main}, respectively.
Section~\ref{sec:end} gives a logarithmic bound for two classes of base graphs.
\end{revision}

\section{Preliminaries}\label{sec:prelim}
\begin{revision}
For a positive integer $a$, write $[a]=\{1,\ldots,a\}$.
For a graph $F$, let $e(F)=|E(F)|$, let $N_F(x)$ be the neighbourhood
of $x$, and write $d_F(x)=|N_F(x)|$. We use $\delta(F)$ and $\Delta(F)$
for the minimum and maximum degrees, and $\alpha(F)$, $\omega(F)$ and
$\chi(F)$ for the independence, clique and chromatic numbers.
For $X\subseteq V(F)$, write $F[X]$ for the induced subgraph on $X$
and $F-X$ for the graph obtained by deleting $X$. We distinguish the
common neighbourhood from the external neighbourhood by writing
\[
 \Gamma_F(X)=\bigcap_{x\in X}N_F(x),\qquad
 \partial_F(X)=\biggl(\bigcup_{x\in X}N_F(x)\biggr)\setminus X.
\]
In particular, $\Gamma_F(\emptyset)=V(F)$ and
$\partial_F(\emptyset)=\emptyset$.
In a two-colouring, $e_{\mathrm{red}}(X)$ counts the red edges with both
ends in $X$, and $N_{\mathrm{red}}(x)$ denotes the red neighbourhood of $x$.
\end{revision}

The density of a graph on $M\ge2$ vertices is its number of edges divided by $\binom{M}{2}$.
\rev{By the definition in Section~\ref{sec:intro},
$\degen(F)$ is the least nonnegative integer $b$ such that every
nonempty subgraph of $F$ has a vertex of degree at most $b$.
A graph $F$ is \emph{$b$-degenerate} if $\degen(F)\le b$.}

A \emph{Ramsey colouring for $G$} is a red--blue edge-colouring of
$K_{r(G)-1}$ with no monochromatic copy of $G$. \rev{For $r(G)\ge3$ and $0<\varepsilon\le\tfrac12$, we say that $G$ is}
\emph{$\varepsilon$-Ramsey-balanced} if there is a Ramsey colouring
for $G$ in which each colour class has edge density at least
$\varepsilon$. \rev{The following estimates are taken from
Proposition~3.1, Lemma~3.4 and Proposition~1.4 of~\cite{wig}, respectively.}

\Needspace{8\baselineskip}
\begin{theorem}[Wigderson~\cite{wig}]\label{thm:wig}
\rev{Let $G$ be a graph, $v\in V(G)$ and $H=G-v$.}
\begin{enumerate}
\item[\rm (i)] If $\degen(H)=d\ge1$, then $r(G)\le4d\,r(H)$.
\item[\rm (ii)] \rev{If $\degen(H)=d\ge1$, then $r(H)\ge 2^{d/2}$.}
\item[\rm (iii)] If $0<\eta\le1/2$ and $G$ is $\eta$-Ramsey-balanced, then
$r(G)\le (4/\eta)\,r(H)$.
\end{enumerate}
\end{theorem}

We next recall a theorem of Erd\H{o}s and Szemer\'edi~\cite[Theorem~2]{es}
on cliques and independent sets in sparse graphs. They stated their
bound in terms of the number of edges, and we use a formulation in
terms of edge density.

\begin{theorem}[Erd\H{o}s--Szemer\'edi~\cite{es}]\label{thm:es}
There is an absolute constant $c>0$ such that if $0<\delta\le1/2$,
$s\ge 1/\delta$ is an integer, and $P$ is a graph on $s$ vertices of
edge density at most $\delta$, then
\begin{revision}
\[
 \max\{\omega(P),\alpha(P)\}
 \ge c\,\frac{\log s}{\delta\log(1/\delta)}.
\]
\end{revision}
\end{theorem}
\rev{Indeed, put $u=\lfloor 1/\delta\rfloor$. Then $2\le u\le s$,
$e(P)\le\delta\binom{s}{2}<s^2/u$ and $u\ge1/(2\delta)$.
The assertion follows from \cite[Theorem~2]{es} with a change in the
absolute constant.}

\begin{revision}
We use the following consequence of the vertex partition in
Lee~\cite[Lemma~3.1]{lee}. We include the short argument to specify
the order in which the layers will be embedded.
\end{revision}
\begin{lemma}
\label{lem:lee}
\begin{revision}
Let $F$ be a $b$-degenerate graph on $h\ge 2$ vertices, where $b\ge1$.
There is a partition $V(F)=V_1\sqcup\cdots\sqcup V_t$ with
$t\le 1+\lfloor\log h\rfloor$ such that every $x\in V_j$ has at most
$4b$ neighbours in $V_1\cup\cdots\cup V_j$.
\end{revision}
\end{lemma}
\begin{proof}
\begin{revision}
Every nonempty induced subgraph on $u$ vertices has at most $bu$ edges,
as one sees by successively deleting a vertex of degree at most $b$.
Thus at least half of its vertices have degree at most $4b$.
Remove all such vertices in one step and repeat on the remaining
graph. After $i$ steps at most $h/2^i$ vertices remain. List the
nonempty sets removed in reverse order as $V_1,\ldots,V_t$.
When $V_j$ was removed, the vertices still present were precisely
$V_1\cup\cdots\cup V_j$. This gives the required bound.\qedhere
\end{revision}
\end{proof}

\rev{Let $R(3,k)$ be the least integer $M$ such that every graph on $M$
vertices contains a triangle or an independent set of size $k$.
In Section~\ref{sec:main} we use the lower bound in the following estimate.
The upper bound is due to Ajtai, Koml\'os and Szemer\'edi, and the lower
bound to Kim.}
\begin{theorem}[{Ajtai--Koml\'os--Szemer\'edi~\cite{aks}
                 and Kim~\cite{kim}}]\label{thm:kim}
As $k\to\infty$,
\[
    R(3,k)=\Theta\!\left(\frac{k^2}{\log k}\right).
\]
\end{theorem}

\section{Proof of Theorem~\ref{thm:upper}}\label{sec:count}
For a graph $P$ and a positive integer $T$, let $k_T(P)$ denote the number of
$T$-cliques in $P$.
An \emph{ordered $T$-clique} of $P$ is a sequence $(w_1,\ldots,w_T)$
of distinct vertices of $P$ such that $w_iw_j\in E(P)$ for all
$1\le i<j\le T$.

\begin{revision}
Our starting point is the ordered-clique argument of Dragani\'c and
Sudakov~\cite[Sections~2.1--2.2]{ds}. We use their rule for embedding an
independent set in each round and their method of counting failed
embeddings in reverse order. The point of the following version is
that a vertex may have arbitrarily many neighbours in later layers.
For a partition into $t$ layers, we divide the clique into $2t$ segments. Any $t$ good segments suffice
for the embedding, so a failed embedding supplies separate counting
restrictions in at least $t$ disjoint segments.
\end{revision}
\begin{lemma}\label{lem:count}
Let $t,D$ be positive integers, and let $F$ be a graph on $h\ge 1$ vertices
with a partition
$
V(F)=V_1\sqcup\cdots\sqcup V_t
$
such that
\begin{equation}
|N_F(x)\cap(V_1\cup\cdots\cup V_j)|\le D
\qquad(1\le j\le t,\ x\in V_j).
\label{eq:layers}
\end{equation}
Set $T=8Dt$. If $P$ is an $F$-free graph on $N$ vertices, then
\begin{equation}
k_T(P)\le \frac{2^T h^{3T/8}N^{3T/4}}{T!}.
\label{eq:count}
\end{equation}
\end{lemma}
\begin{proof}
\rev{If $k_T(P)=0$, the assertion is immediate. We may therefore assume
that $P$ contains a $T$-clique, so in particular $N\ge T$.}
Let $\mathcal A$ be the family
of all ordered $T$-cliques of $P$. Each $T$-clique has exactly $T!$ orderings,
and therefore
$
|\mathcal A|=T!\,k_T(P).
$

Fix an ordered $T$-clique $\sigma=(w_1,\ldots,w_T)\in\mathcal A$
and divide its $T$ positions into $2t$ consecutive segments of length
$4D$, labelled $B_1,\ldots,B_{2t}$ from left to right. For $1\le i\le T$, write
$U_i=\{w_{i+1},\ldots,w_T\}$,
so that $U_T=\emptyset$. \rev{For a tuple $\mathbf y=(y_1,\ldots,y_D)\in V(P)^D$,
with repetitions allowed, define}
\begin{revision}
\[
 A_i(a;\mathbf y)=\Gamma_P\bigl(U_i\cup\{y_1,\ldots,y_a\}\bigr)
 \qquad (0\le a\le D).
\]
Here $A_i(0;\mathbf y)=\Gamma_P(U_i)$ and the sets decrease under
inclusion as $a$ increases.
\end{revision}
If $|A_i(a;\mathbf y)|<h$ for some $a$, let $a_0$ be the first such
index and set $S_i(\mathbf y)=A_i(a_0;\mathbf y)$. If no such index exists, set $S_i(\mathbf y)=\emptyset$. Then $|S_i(\mathbf y)|<h$, and whenever
$|A_i(a;\mathbf y)|<h$, we have
$A_i(a;\mathbf y)\subseteq S_i(\mathbf y)$.

We call a segment $B$ \emph{bad} for $\sigma$ if there exists a tuple
$\mathbf y\in V(P)^D$ such that at least $3D$ indices $i\in B$ satisfy
$w_i\in S_i(\mathbf y)$.  \rev{All other segments are called \emph{good}.}

\medskip\noindent\rev{\textit{Embedding along good segments.}} We next show that $\sigma$ has at most $t-1$ good segments.

\rev{Suppose otherwise and choose $t$ good segments} $B_{s_1},\ldots,B_{s_t}$ with
$s_1<\cdots<s_t$. We process the layers $V_1,\ldots,V_t$ in order. The embedding of
$V_j$ into $P$ proceeds in $4D$ rounds, one for each position in
$B_{s_j}$.
We may embed several vertices in a single round. We show below that
these $4D$ rounds suffice to embed every vertex of $V_j$.

We proceed by induction on $j$. Suppose that $V_1,\ldots,V_{j-1}$
have already been embedded and that we are about to begin round $i$
for layer $V_j$, where $i\in B_{s_j}$.
\begin{revision}
Write $Z_i$ for the set of vertices already embedded before round $i$
and $\varphi_i\colon Z_i\to V(P)$ for the current embedding.
For each $x\in V_j\setminus Z_i$, put
\[
 E_i(x)=\varphi_i\bigl(N_F(x)\cap Z_i\bigr),\qquad
 C_i(x)=\Gamma_P\bigl(U_i\cup E_i(x)\bigr).
\]
Thus $E_i(x)$ includes the images of neighbours embedded in earlier
layers and in earlier rounds of $V_j$. We have $|E_i(x)|\le D$
by~\eqref{eq:layers}. We keep used vertices in the definition of
$C_i(x)$ and exclude them only when choosing an image.
\end{revision}

An unembedded vertex $x\in V_j$ is called \emph{active} in round $i$
if $|C_i(x)|\ge h$.
Let $X_i$ be the set of all such vertices, and choose a maximal
independent set $J_i$ in $F[X_i]$. Maximality ensures that every vertex of $X_i\setminus J_i$ has a
neighbour in $J_i$.

Embed the vertices of $J_i$ in any order, each into an unused vertex of its own
candidate set. Since $|C_i(x)|\ge h=|V(F)|$, an unused candidate is always
available. The vertices of $J_i$ are pairwise nonadjacent in $F$, so embedding
one imposes no new adjacency condition on the others, and their candidate sets
remain valid during the round. Once an image is chosen, it is forbidden for all
later choices. \rev{In particular, an image chosen in round $i'$ is adjacent to each
$w_i$ with $i>i'$, even if position $i$ belongs to a skipped segment.}

Suppose that $x\in V_j$ is still unembedded at the end of its segment. In every
round in which $x$ was active, it belonged to $X_i\setminus J_i$, and so a
neighbour of $x$ in $V_j$ was embedded in that round. Different rounds embed
different neighbours. By~\eqref{eq:layers}, $x$ has at most $D$ neighbours in
$V_1\cup\cdots\cup V_j$, and hence it was active in at most $D$ rounds and
inactive in at least $4D-D=3D$ rounds.

\begin{revision}
To account for all the inactive rounds with a single tuple, list the
images of the neighbours of $x$ embedded by the end of this segment
in the order in which they were chosen. There are at most $D$ such
images by~\eqref{eq:layers}. Append arbitrary vertices of $P$ to
obtain $\mathbf y\in V(P)^D$. For every round $i$ of the segment,
the images already present form a prefix of this same list. Thus, with
$a_i=|E_i(x)|$,
\[
 E_i(x)=\{y_1,\ldots,y_{a_i}\},\qquad
 C_i(x)=A_i(a_i;\mathbf y).
\]
\end{revision}
In every inactive round $i$, we have $|C_i(x)|<h$, and hence
$C_i(x)\subseteq S_i(\mathbf y)$ by nesting.
Moreover, $w_i\in C_i(x)$. Indeed, $w_i$ is adjacent to all of $U_i$ because
the ordered vertices span a clique, and each vertex of $E_i(x)$ was chosen in
\rev{an earlier round $i'<i$ and is adjacent to $w_i$ since $w_i\in U_{i'}$.} Thus
$w_i\in S_i(\mathbf y)$ for at least $3D$ positions of the segment. This single
tuple witnesses that the segment is bad, a contradiction.

\rev{Consequently every vertex of $V_j$ is embedded by the end of
its segment. Induction on $j$ gives the forbidden copy of $F$.}

\medskip\noindent\rev{\textit{Counting in reverse order.}
At most $t-1$ of the $2t$ segments are good. For each $\sigma\in\mathcal A$,
choose $t$ of its at least $t+1$ bad segments.} For each chosen segment $B$, the definition of
badness gives a tuple $\mathbf y_B\in V(P)^D$ such that
$w_i\in S_i(\mathbf y_B)$ for at least $3D$ indices $i\in B$. Let $I_B$ be a
set of exactly $3D$ such indices.

\rev{A record $\mathcal D$ consists of the chosen segments, their
tuples $\mathbf y_B$ and their index sets $I_B$. Every ordered clique
has at least one record, so we may count all compatible pairs
$(\sigma,\mathcal D)$.}

There are at most $\binom{2t}{t}\left(N^D\binom{4D}{3D}\right)^t$
\rev{choices for $\mathcal D$. Fix a record and expose the vertices
in the order $w_T,w_{T-1},\ldots,w_1$. At step $i$ the suffix $U_i$
is known. If $i\in I_B$, the fixed tuple $\mathbf y_B$ and $U_i$
determine every set $A_i(a;\mathbf y_B)$, and hence $S_i(\mathbf y_B)$,
without using $w_i$.} Since $w_i$ must lie in
this set and $|S_i(\mathbf y_B)|<h$, there are fewer than $h$ choices
at each of the $3Dt$ chosen indices and at most $N$ choices at each
remaining index. Thus at most $h^{3Dt}N^{T-3Dt}$ ordered $T$-cliques are compatible
with \rev{$\mathcal D$}. Summing over all \rev{records}, we obtain
\begin{align*}
|\mathcal A|
&\le \binom{2t}{t}\left(N^D\binom{4D}{3D}\right)^t
     h^{3Dt}N^{T-3Dt}\\
&\le 2^{2t+4Dt}h^{3Dt}N^{T-2Dt}
 \le 2^T h^{3T/8}N^{3T/4},
\end{align*}
where the last inequality uses $T=8Dt$ and $D\ge1$.
Dividing by $T!$ proves~\eqref{eq:count}.
\end{proof}

\begin{revision}
To obtain a lower bound on the clique count, we follow the sampling
argument of Dragani\'c and Sudakov~\cite[Section~3.7]{ds}. We keep
the dependence on $T$ explicit so that the same comparison applies to
the two-layer partition in Section~\ref{sec:end}.
\end{revision}

\begin{lemma}
\label{lem:comparison}
\begin{revision}
Let $G$ have $h$ vertices, let $v\in V(G)$, set $H=G-v$ and put
$d=\degen(H)\ge1$ and $q=r(G)/r(H)\ge64$.
Suppose that $G$ has a partition satisfying~\eqref{eq:layers} with
$F=G$ and parameters $D,t$. Put $T=8Dt$. There is an absolute
constant $A>0$ such that
\begin{equation}\label{eq:balance}
 \frac d2\le \log(r(G)-1)
 \le A\left(\log h+\frac{T\log q}{q}\right).
\end{equation}
\end{revision}
\end{lemma}

\begin{proof}
\begin{revision}
Ordering the vertices by layers shows that $G$ is $D$-degenerate,
so $d\le D$. Parts (i) and (ii) of Theorem~\ref{thm:wig} give $q\le4d$ and
$\log r(H)\ge d/2$. Thus $N=r(G)-1=q\,r(H)-1\ge r(H)$, proving
the lower bound in~\eqref{eq:balance}.
\end{revision}
\rev{Fix a Ramsey colouring of $K_N$ for $G$.} Put
$\varepsilon=8/q\le1/8$. If both colours had density at least
$\varepsilon$, then this colouring itself would show that $G$ is
$\varepsilon$-Ramsey-balanced, and Theorem~\ref{thm:wig}(iii) would give
$q\le4/\varepsilon=q/2$, a contradiction. Hence some colour has density
less than $\varepsilon$. Call this colour red and denote its density
by $p$.

For the absolute constant $c$ in Theorem~\ref{thm:es}, define
\begin{equation}
 R=\left\lceil\max\left\{T,\frac1\varepsilon,
       2^{(2/c)\,\varepsilon\log(1/\varepsilon)\,T}\right\}\right\rceil .
 \label{eq:R}
\end{equation}
We first consider the case $N\ge R$. Choose an $R$-element subset $S$ of $V(K_N)$ uniformly at random.
\rev{Let $X=e_{\mathrm{red}}(S)/\binom{R}{2}$ be the red edge density on $S$.}
Each of the $p\binom{N}{2}$ red edges has both endpoints in $S$
with probability $\binom{R}{2}/\binom{N}{2}$. Hence,
$\mathbb E[e_{\mathrm{red}}(S)]=p\binom R2$ and $\mathbb E[X]=p$.
Markov's inequality now yields
$\Pr(X>2\varepsilon)\le p/(2\varepsilon)<1/2$. In particular, at least
$\binom NR/2$ sets $S$ have red density at most $2\varepsilon$.

For each such $S$, apply Theorem~\ref{thm:es} to the red graph on $S$
\rev{with $s=R$ and $\delta=2\varepsilon$.
Indeed, $2\varepsilon\le1/4$ and
$R\ge1/\varepsilon\ge1/(2\varepsilon)$.}
By~\eqref{eq:R}, the theorem guarantees a monochromatic
clique of order at least
\[
 \frac{c\log R}{2\varepsilon\log(1/(2\varepsilon))}
 \ \ge\ \frac{\log(1/\varepsilon)}{\log(1/(2\varepsilon))}\,T
 \ \ge\ T.
\]
Thus each of these $R$-sets contains a monochromatic clique of order
exactly $T$.

\begin{revision}
Let $m$ be the number of monochromatic $T$-cliques in the colouring.
Each lies in exactly $\binom{N-T}{R-T}$ sets of order $R$.
Counting pairs consisting of such a clique and a set containing it gives
$m\binom{N-T}{R-T}\ge\binom NR/2$. A colour class $P$ containing at
least half the monochromatic $T$-cliques therefore satisfies
\[
 k_T(P)\ge\frac m2
 \ge\frac14\frac{\binom NT}{\binom RT}
 =\frac14\prod_{i=0}^{T-1}\frac{N-i}{R-i}
 \ge\frac14\left(\frac NR\right)^T,
\]
since $N\ge R\ge T$.
\end{revision}

Since the fixed Ramsey colouring contains no monochromatic copy of $G$,
the graph $P$ is $G$-free. Apply Lemma~\ref{lem:count} with $F=G$ \rev{and the given partition. We obtain}
\[
 \frac14\left(\frac NR\right)^T\le k_T(P)
       \le\frac{2^T h^{3T/8}N^{3T/4}}{T!}.
\]
Collecting the powers of $N$ and raising both sides to the power $4/T$
gives
\[
 N\le\frac{2^{4+8/T}}{(T!)^{4/T}}\,h^{3/2}R^4
   \le 32h^{3/2}R^4,
\]
as $T\ge8$. In the remaining case $N<R$ the same bound holds
immediately, since $h,R\ge1$. We have therefore shown in both cases
that
\begin{equation}
 \log N\le 5+\tfrac32\log h+4\log R.\label{eq:host}
\end{equation}

\begin{revision}
Since $1/\varepsilon=q/8\le d/2<T$, the definition of $R$ gives
\[
 \log R\le 1+\max\left\{\log T,\frac{16T}{cq}\log(q/8)\right\}.
\]
As $T\ge8d\ge2q$ and $(\log x)/x$ is decreasing for $x\ge64$,
we also have $\log T\le T(\log q)/q$. Substitution
into~\eqref{eq:host} proves~\eqref{eq:balance}.
\qedhere
\end{revision}
\end{proof}
\begin{revision}
We record how the number of layers affects the ratio when the
degeneracy is large. This will also give the two-layer estimate
used in Section~\ref{sec:end}.
\end{revision}
\begin{corollary}\label{cor:layers}
\begin{revision}
Let $G$ be a graph on $h\ge2$ vertices, let $v\in V(G)$ and put
$H=G-v$. Suppose that $G$ admits a partition satisfying~\eqref{eq:layers}
with $F=G$ and parameters $D,t$.
There are absolute constants $A_0,C_0>0$ such that, if
$d=\degen(H)\ge A_0\log h$ and $d\ge1$, then
\[
 \frac{r(G)}{r(H)}\le C_0\,\frac{Dt}{d}\log\!\left(\frac{2Dt}{d}\right).
\]
\end{revision}
\end{corollary}
\begin{proof}
\begin{revision}
Take $A\ge1$ as in Lemma~\ref{lem:comparison} and put $A_0=4A$.
Write $q=r(G)/r(H)$ and $b=Dt/d$. Since $d\le D$, we have $b\ge1$,
so the assertion is immediate when $q<64$. For $q\ge64$,
we have $d/2-A\log h\ge d/4$. Therefore~\eqref{eq:balance} with
$T=8Dt$ gives
\[
 \frac d4\le 8ADt\,\frac{\log q}{q},
 \qquad\text{and hence}\qquad
 \frac{q}{\log q}\le32Ab.
\]
For $q\ge64$ we have $\log q\le\sqrt q$, whence
$\sqrt q\le32Ab$. It follows that $\log q\le2\log(32Ab)$ and hence
$q\le64Ab\log(32Ab)$. Since $A$ is absolute and $b\ge1$, this is
$O(b\log(2b))$, as required.\qedhere
\end{revision}
\end{proof}

\begin{proof}[\bf Proof of Theorem~\ref{thm:upper}]
Fix a sufficiently large integer $n$, a graph $G$ on $h=n+1$ vertices,
and a vertex $v\in V(G)$. Put $H=G-v$, $d=\degen(H)$ and $q=r(G)/r(H)$.

If $d=0$, then $H$ is edgeless and $r(H)=n$, while $G$ is a spanning
subgraph of $K_{1,n}$. In any red--blue colouring of $K_{2n}$, every
vertex is incident with at least $n$ edges of the same colour. Hence
$r(G)\le2n$ and $q\le2$.
\rev{If $1\le d<A_0\log h$, then Theorem~\ref{thm:wig}(i) gives
$q\le4d=O(\log n)$. We may thus assume $d\ge A_0\log h$, where
$A_0$ is as in Corollary~\ref{cor:layers}.}

Order the vertices of $H$ so that each vertex has at most $d$ neighbours
preceding it, and place $v$ at the beginning of this ordering. Then
every vertex of $G$ has at most $d+1$ preceding neighbours, so $G$ is
$(d+1)$-degenerate.
\begin{revision}
Apply Lemma~\ref{lem:lee} with $F=G$ and $b=d+1$.
The resulting partition satisfies~\eqref{eq:layers} with
$D=4(d+1)$ and $t\le1+\lfloor\log h\rfloor$. Thus $Dt/d=O(\log n)$,
and Corollary~\ref{cor:layers} yields
$q=O(\log n\,\log\log n)$.
\end{revision}

Together with the preceding cases, this bound holds uniformly over
all pairs $(G,v)$. Taking the maximum proves~\eqref{eq:upper}.
\end{proof}

\section{Proof of Theorem~\ref{thm:main}}\label{sec:main}
\begin{revision}
For an integer $L\ge1$, let $S_L(J)$ be the graph obtained from a graph
$J$ by replacing each edge by a path of exactly $L$ edges. All internal
vertices are new and the replacement paths have pairwise disjoint
interiors. We call the original vertices of $J$ the \emph{branch vertices}.
In particular,
\[
 |V(S_L(J))|=|V(J)|+(L-1)e(J).
\]

Alon~\cite[Corollary~1.2]{alon} proved a linear Ramsey bound for
subdivisions in which each edge is subdivided at least once.
Kim et al.~\cite[Theorem~1.1]{kltwyy} proved that an average degree
of order $e(J)$ forces a subdivision with all replacement paths of
the same length when $J$ has no isolated vertices. For our construction,
the length must be fixed \emph{before} the colouring is given.
The same length must work in either colour class as soon as that
class has density at least $p$ and meets the size requirements
below.
\end{revision}

\begin{lemma}
\label{lem:embedding}
\begin{revision}
For every $0<p\le1/2$ there is an even integer $L=L(p)\ge2$ with
\[
 L=O\bigl(\log(2/p)\log\log(2/p)\bigr)
\]
such that the following holds. Let $P$ be a graph on $M$ vertices
with edge density at least $p$. If $M\ge128^2 L/p^2$, then $P$
contains a copy of $S_L(J)$ for every graph $J$ satisfying
\begin{equation}\label{eq:uniform-subdivision-size}
 |V(J)|+Le(J)\le \frac{pM}{2048}.
\end{equation}
\end{revision}
\end{lemma}

\begin{proof}
\begin{revision}
Put $u=\log(8/p)$, so $u\ge4$, and set
\[
 \eta=\frac1u,\qquad
 \rho=1+\left\lceil 2(u+1)\log\bigl(2(u+4)\bigr)\right\rceil,
 \qquad L=2\rho+2.
\]
Then $L$ is even and $L=O(u\log u)$, as required.
Put $a=pM/128$. The lower bound on $M$ gives
\begin{equation}\label{eq:threshold}
 \frac{a^2}{M}\ge L,\qquad a\ge\frac{128L}{p}\ge256L.
\end{equation}
We will find a bipartite subgraph in which any two vertices of the same
class can be joined by a path of length exactly $L$, even after the
deletion of up to $a/16$ other vertices.

\medskip\noindent\emph{Choosing the bipartite subgraph.}
Assign each vertex independently to one of two classes, each with
probability $1/2$. Each edge crosses this partition with probability
$1/2$. Hence $P$ has a spanning bipartite
subgraph $P_0$ with at least $pM(M-1)/4\ge pM^2/8$ edges.
Define
\[
 g(x)=(x-a/2)x^\eta\qquad(x\ge a).
\]
Among the induced subgraphs of $P_0$ on at least $a$ vertices, take
one, say $F$, maximising $e(F)/g(|V(F)|)$. Write $h=|V(F)|$ and
$m=e(F)$. The shift by $a/2$ gives enough external neighbours to
avoid previously used vertices. The factor $x^\eta$ controls
the growth of balls.

Since $h\ge a$ and $u\ge4$,
\[
 \left(\frac hM\right)^\eta
 \ge (p/128)^{1/u}=2^{-(u+4)/u}\ge\frac14.
\]
Comparing $F$ with $P_0$ gives
\[
 \frac mh\ge \frac{pM}{8}
   \frac{1-a/(2h)}{1-a/(2M)}
   \left(\frac hM\right)^\eta
 \ge \frac{pM}{64}=2a.
\]
As $m\le h(h-1)/2$, we have $h\ge4a+1$. In particular, $h-1\ge a$,
so we may compare $F$ with $F-v$ for every $v\in V(F)$. Thus
\[
 m-d_F(v)\le m\,\frac{g(h-1)}{g(h)}
 \le m\left(1-\frac{1}{h-a/2}\right),
\]
and consequently $\delta(F)\ge m/(h-a/2)\ge2a$.

\medskip\noindent\emph{Two bounds on the external neighbourhood.}
Let $X\subseteq V(F)$ with $a\le\xi=|X|\le h/2$. Put
$w=|\partial_F(X)|$ and $y=\xi+w$. Both $y$ and $h-\xi$ are at least
$a$, so we may apply maximality to $F[X\cup\partial_F(X)]$ and
$F-X$. Their edge sets cover $E(F)$, whence
\[
 m\le e(F[X\cup\partial_F(X)])+e(F-X)
    \le \frac{m}{g(h)}\bigl(g(y)+g(h-\xi)\bigr).
\]
It follows that
\[
 g(y)\ge g(h)-g(h-\xi)
 \ge (h-a/2)h^\eta-(h-\xi-a/2)h^\eta=\xi h^\eta.
\]
On the other hand, $g(y)\le(y-a/2)h^\eta$ and
$g(y)\le y^{1+\eta}$. These two inequalities give, respectively,
\begin{equation}\label{eq:expand}
 w\ge a/2,\qquad
 y\ge \xi\left(\frac h\xi\right)^{1/(u+1)},
\end{equation}
where $\eta/(1+\eta)=1/(u+1)$.

\medskip\noindent\emph{Distances after vertex deletion.}
Take any $Z\subseteq V(F)$ with $|Z|\le a/4$. For an arbitrary vertex
of $F-Z$, let $B_i$ be the ball of radius $i$ about it in $F-Z$ and
write $b_i=|B_i|$. We have $b_1\ge1+2a-|Z|\ge a$.
If $i\ge1$ and $b_i\le h/2$, apply~\eqref{eq:expand} with $X=B_i$.
At most $|Z|\le w/2$ of the $w$ external neighbours in $F$ have been
deleted. Each of the others belongs to $B_{i+1}\setminus B_i$.
Therefore, with $\xi=b_i$,
\[
 b_{i+1}\ge \xi+\frac w2
   =\frac{\xi+y}{2}\ge\sqrt{\xi y}
   \ge b_i\left(\frac h{b_i}\right)^{1/(2(u+1))}.
\]
Equivalently,
\[
 \log\frac h{b_{i+1}}
 \le \left(1-\frac1{2(u+1)}\right)\log\frac h{b_i}.
\]
If $b_\rho\le h/2$, then this estimate holds for all $1\le i<\rho$.
Since $\log(h/b_1)\le\log(M/a)=u+4$, iteration and
$1-\theta\le2^{-\theta}$ for $0\le\theta\le1$ give
\[
 1\le\log\frac h{b_\rho}
 \le (u+4)2^{-(\rho-1)/(2(u+1))}\le\tfrac12,
\]
where the last inequality follows from the choice of $\rho$.
This contradiction shows that every ball of radius $\rho$ in $F-Z$ has more
than $h/2$ vertices. Any two such balls intersect, so any two surviving
vertices can be joined in $F-Z$ by a path of length at most
$2\rho=L-2$.

\medskip\noindent\emph{Obtaining the prescribed length.}
Fix distinct vertices $v_1,v_2$ in the same bipartition class $Y$ of
$F$, and fix $W\subseteq V(F)\setminus\{v_1,v_2\}$ with $|W|\le a/16$.
We first construct a path on which several vertices are adjacent to
$v_1$. This will let us choose where to enter the path after we know
the distance from its last vertex to $v_2$ in the remaining graph.

Put $A=N_F(v_1)\setminus W$ and $Y'=Y\setminus(W\cup\{v_1,v_2\})$.
Let $P_*$ be the bipartite graph on $A\cup Y'$ consisting of all
edges of $F$ between $A$ and $Y'$. We have $|A|\ge a$, and each
vertex of $A$ has at least $2a-|W|-2\ge a$ neighbours in $Y'$.
Hence $e(P_*)\ge a^2$. Repeatedly delete vertices of current degree
less than $\lambda=a^2/M$. If all vertices were deleted, counting
each edge when its first endpoint was deleted would give
$e(P_*)<\lambda|V(P_*)|\le a^2$. Thus a nonempty subgraph of minimum
degree at least $\lambda\ge L$ remains, by~\eqref{eq:threshold}.

This subgraph meets both classes. Starting at a remaining vertex of $A$,
greedily extend a simple path $P_1$ to length $L-1$. At each step fewer
than $L$ neighbours of the current endpoint have already been used.
Since $L$ is even, the other endpoint $z$ lies in $Y'$.
The path $P_1$ avoids $v_1,v_2$ and $W$. Delete
\[
 Z=W\cup\{v_1\}\cup\bigl(V(P_1)\setminus\{z\}\bigr).
\]
By~\eqref{eq:threshold}, $|Z|\le a/16+L\le a/4$. Both $z$ and $v_2$
survive. By the distance bound, there is a simple $z$--$v_2$ path
$P_2$ in $F-Z$ of length $j\le L-2$. Its length is even since
$z,v_2\in Y$. Thus $i=L-j-1$ is odd and $1\le i\le L-1$.
The vertex $v_*$ reached by going back $i$ steps from $z$ along $P_1$
lies in $A$ and is adjacent to $v_1$. The path $P_2$ meets $P_1$ only
at $z$ and avoids $v_1$. Hence the edge $v_1v_*$, the $v_*$--$z$
subpath of $P_1$ and $P_2$ form a simple $v_1$--$v_2$ path of length
$1+i+j=L$ avoiding $W$.

\medskip\noindent\emph{Embedding the subdivision.}
Each bipartition class of $F$ has size at least $\delta(F)\ge2a$.
By~\eqref{eq:uniform-subdivision-size},
$|V(J)|+Le(J)\le a/16$, so we can place the branch vertices
injectively in one class. Process the edges of $J$ in any order.
For the current edge, let $v_1,v_2$ be the images of its endpoints
and take $W$ to consist of all other branch images and all internal
vertices of paths chosen earlier. Since
$|W|\le |V(J)|+Le(J)\le a/16$, the preceding construction supplies
a path of length $L$ between $v_1$ and $v_2$ avoiding $W$. The paths
have pairwise disjoint interiors, and their internal vertices avoid
all branch images. This gives a copy of $S_L(J)$ in $F\subseteq P$.
\qedhere
\end{revision}
\end{proof}

\begin{revision}
The next lemma supplies the graph to be subdivided. We prescribe its
edge count to control the final order, and a leaf at which to attach
the clique. The last assertion will exclude a red cone in the
lower-bound colouring.
\end{revision}

\begin{lemma}\label{lem:base}
\begin{revision}
For every sufficiently large multiple $t$ of eight, there is a connected
graph $J$ on $t$ vertices with $101t$ edges, maximum degree at most
$404$ and a leaf $x_0$, such that any two disjoint sets of $t/4$
vertices are joined by an edge. Moreover, for every integer $L\ge1$,
deleting any set of at most $t/8$ vertices from $S_L(J)$ leaves a
component containing more than $t/4$ branch vertices.
\end{revision}
\end{lemma}
\begin{proof}
\begin{revision}
Let $V$ have size $t$, fix $x_0\in V$ and put $V'=V\setminus\{x_0\}$.
Choose $100$ independent uniform random permutations of $V'$.
For each permutation $\pi$ add the edge $\{v,\pi(v)\}$ for every
$v\in V'$ with $\pi(v)\ne v$, keeping just one copy of each edge.
Each permutation contributes at most two edges at any vertex, so
the resulting graph has maximum degree at most $200$.

Fix disjoint $t/4$-sets $A,B\subseteq V$ and write $A'=A\cap V'$,
$B'=B\cap V'$, $a_1=|A'|$ and $a_2=|B'|$. Both $a_1$ and $a_2$
are at least $t/5$ for $t\ge20$. For a uniform permutation $\pi$,
the image of $A'$ is a uniform $a_1$-subset of $V'$, so
\[
 \Pr\bigl(\pi(A')\cap B'=\emptyset\bigr)
 =\frac{\binom{t-1-a_2}{a_1}}{\binom{t-1}{a_1}}
 \le\left(1-\frac{a_2}{t-1}\right)^{a_1}
 \le \exp\!\left(-\frac{a_1a_2}{t-1}\right)
 \le \exp(-t/25).
\]
If no edge joins $A$ and $B$, this event occurs for every permutation.
There are at most $3^t$ ordered pairs of disjoint subsets. Independence
and the union bound show that the probability of failure for any pair
is at most $3^t\exp(-4t)<1$.

Fix a successful choice and add the edges of a spanning path starting
at $x_0$. The graph is now connected, $x_0$ has degree one, the
maximum degree is at most $202$, and the number of edges is at most
$101(t-1)$. While the number of edges is less than $101t$, the degree
sum is less than $202t$. Thus fewer than $t/2$ vertices have degree at
least $404$. For $t\ge816$ there are more than $404$ vertices in $V'$
of degree at most $403$. Two of them must be nonadjacent, so we can
join them without affecting $x_0$ or exceeding the degree bound.
These additions preserve the edge between each pair of disjoint
$t/4$-sets. Repeating this step gives the required graph $J$.
\end{revision}

\begin{revision}
Fix $L\ge1$ and let $X\subseteq V(S_L(J))$ with $|X|\le t/8$.
Identify the branch vertices with $V(J)$. For each edge of $J$
whose replacement path has an internal vertex in $X$, select one
of its endpoints. Let $D_X$ be the set of selected endpoints together
with $X\cap V(J)$. Distinct replacement paths have disjoint interiors,
so $|D_X|\le |X|$. If an edge survives in $J-D_X$, its replacement path
avoids $X$ entirely. Hence each component $C$ of $J-D_X$ gives a
connected subgraph $S_L(C)$ of $S_L(J)-X$ containing $|V(C)|$
branch vertices.
\end{revision}

\rev{It remains to show that some component of $J-D_X$ has more
than $t/4$ vertices.} Suppose that all components of \rev{$J-D_X$}
have order at most $t/4$.
We may add components one at a time until
their union first contains at least $t/4$ vertices. This is possible since \rev{$|V(J-D_X)|\ge 7t/8$},
and the union has order at most $t/2$. The remaining components
have at least $3t/8$ vertices altogether. Choosing $t/4$ vertices
from the union and $t/4$ from the remaining components gives two
disjoint sets with no edge between them in \rev{$J$}, a contradiction.
\end{proof}

\begin{revision}
\medskip\noindent\textbf{The construction.}
Fix positive integers $k,s$ with $k\le s\le2k$. Put $p=1/(100k)$
and take $L=L(p)$ from Lemma~\ref{lem:embedding}.
For a sufficiently large multiple $t$ of eight, take $J$ from
Lemma~\ref{lem:base} and put $S=S_L(J)$. Its branch vertex $x_0$
is still a leaf. Identify $x_0$ with one vertex of a disjoint
copy $K$ of $K_s$.
The resulting graph $H=S\cup K$ has $V(S)\cap V(K)=\{x_0\}$ and
\begin{equation}\label{eq:order}
 |V(H)|=t+(L-1)e(J)+s-1=\bigl(1+101(L-1)\bigr)t+s-1.
\end{equation}
Allowing $s$ to vary between $k$ and $2k$ will let us prescribe
$|V(H)|$ exactly. For $k>404$, the vertex $x_0$ has degree $s$ in
$H$, the other vertices of $K$ have degree $s-1$, and all vertices
outside $K$ have degree at most $404$. In particular, only $x_0$ has
degree $s$, so no subgraph has minimum degree $s$. Since $K$ is a
clique and the subdivision is bipartite, we have
\begin{equation}\label{eq:structure}
 \Delta(H)=s,\qquad \degen(H)=s-1,\qquad \chi(H)=s.
\end{equation}
Indeed, $L$ is even, so we may give all branch vertices colour $1$
and alternate colours $1$ and $2$ along each replacement path.
Assigning colours $2,\ldots,s$ bijectively to $V(K)\setminus\{x_0\}$
extends this to a proper $s$-colouring of $H$.
\end{revision}

\Needspace{7\baselineskip}
\begin{proposition}\label{prop:ramsey-bounds}
\begin{revision}
There exist absolute constants $c_1,C_1>0$ such that for every
sufficiently large $k$, every integer $s$ with $k\le s\le2k$, and
every multiple $t$ of eight with $t\ge2^{9k}$, the graph $H$ defined
above satisfies
\[
 r(H^+)\ge c_1\,\frac{tk^2}{\log k}
 \qquad\text{and}\qquad
 r(H)\le C_1tkL.
\]
\end{revision}
\end{proposition}

\begin{proof}
\emph{The lower bound for $r(H^+)$.}
\rev{Set $m=R(3,k)-1$. By the definition of $R(3,k)$ there is a
triangle-free graph $Q$ on $m$ vertices with $\alpha(Q)<k$.
Theorem~\ref{thm:kim} gives $m\ge c_0k^2/\log k$ for an absolute
$c_0>0$ and all sufficiently large $k$.}
\rev{Put $b_0=t/8$ and replace each vertex $i$ of $Q$ by a red clique}
on a set $B_i$ of $b_0$ vertices. For distinct $i,j\in V(Q)$,
colour all edges between $B_i$ and $B_j$ red if $ij\in E(Q)$
and blue otherwise. This gives a red--blue colouring of $K_{mb_0}$.
\rev{A blue clique meets each $B_i$ in at most one vertex and its
indices form an independent set in $Q$. Thus every blue clique has
order less than $k$, whereas $H^+$ contains a $K_{s+1}$ and $s\ge k$.}

\rev{Consider the red neighbourhood $N_{\mathrm{red}}(z)$ of a vertex
$z\in B_i$.} Outside
$B_i$ this neighbourhood is precisely the union of the sets $B_j$
indexed by $j\in N_Q(i)$, and $N_Q(i)$ is independent because $Q$ is
triangle-free. The red graph induced by \rev{$N_{\mathrm{red}}(z)\setminus B_i$} is
therefore a disjoint union of cliques, each of order $b_0$.

Suppose that the colouring contains a red copy of $H^+$, and let
$z\in B_i$ be the image of its apex. Then \rev{$N_{\mathrm{red}}(z)$} contains a red copy $S'$ of $S$.
Set $X=V(S')\cap B_i$. Since \rev{$z\notin V(S')$, we have $|X|\le |B_i|-1<t/8$. Thus}
Lemma~\ref{lem:base} gives a component $C$ of $S'-X$ containing
more than $t/4$ branch vertices. Yet $C$ is a connected red subgraph
of the red graph on \rev{$N_{\mathrm{red}}(z)\setminus B_i$}, so it lies in some $B_{j}$. This is impossible, since each $B_{j}$ has only $t/8$ vertices.

Thus the colouring of $K_{mb_0}$ contains no monochromatic copy
of $H^+$, and hence
$r(H^+)>mb_0\ge c_0tk^2/(8\log k)$.

\emph{The upper bound for $r(H)$.}
\begin{revision}
Put
\[
 N=\left\lceil 16\cdot2048\cdot102\,\frac{Lt}{p}\right\rceil .
\]
For every integer $M'\ge N/16$ we have
\begin{equation}\label{eq:ramsey-host-size}
 |V(J)|+Le(J)=(1+101L)t\le102Lt\le\frac{pM'}{2048}.
\end{equation}
Also $M'\ge 128^2 L/p^2$ for large $k$, since
\[
 \frac{N/16}{128^2 L/p^2}
 \ge\frac{2048\cdot102}{128^2}\,pt
 \ge\frac{102}{8}\,\frac{2^{9k}}{100k}\longrightarrow\infty.
\]
Thus Lemma~\ref{lem:embedding} gives the same subdivision $S$ in
any colour of density at least $p$ on at least $N/16$ vertices.
\end{revision}

Consider an arbitrary red--blue colouring of $K_N$. The
Erd\H{o}s--Szekeres bound~\cite{szekeres} gives
$
    r(K_{2s})\le \binom{4s-2}{2s-1}<2^{4s}\le 2^{8k}.
$
In particular $N\ge 2r(K_{2s})$. \rev{Greedily remove vertex-disjoint monochromatic copies of $K_{2s}$
until fewer than $r(K_{2s})$ vertices remain. The removed cliques
cover at least $N/2$ vertices.} Exchanging the two colours if necessary, we may assume that
the red cliques among them cover at least $N/4$ vertices. \rev{From each of these red cliques select $s$ vertices and let $A$
be the union of the selected sets. Reserve the other $s$ vertices of
each clique for later use. Then $M=|A|\ge N/8$.}

If the red graph on $A$ has density at least $p$, then Lemma~\ref{lem:embedding}
together with \eqref{eq:ramsey-host-size} produces a red copy of $S$
inside $A$. Let $x$ be the image of $x_0$. Then $x$ and any $s-1$ reserved vertices
of its chosen red $K_{2s}$ span a red $K_s$ meeting the copy of $S$
only at $x$. Their union is a red copy of $H$.

\begin{revision}
Suppose now that the red density on $A$ is less than $p$.
Let $A_{\mathrm{low}}$ consist of the vertices of red degree at most $4pM$ in $A$.
The average red degree is less than $p(M-1)$, so $|A_{\mathrm{low}}|\ge3M/4$.
Starting with $U_0=A$, choose $z_{j+1}\in A_{\mathrm{low}}\cap U_j$ and set
\[
 U_{j+1}=U_j\setminus\bigl(\{z_{j+1}\}\cup N_{\mathrm{red}}(z_{j+1})\bigr).
\]
After $j\le s-1$ choices we have
\[
 |A\setminus U_j|\le j(1+4pM)\le 2k+2M/25<M/4,
\]
where the strict inequality holds for large $k$ since
$M\ge N/8\ge 2^{9k}/8$. Hence $|A_{\mathrm{low}}\cap U_j|>M/2$ and all
$s-1$ choices are possible. The chosen vertices form a blue clique
$Y$. Its common blue neighbourhood in $A$ is $U=U_{s-1}$, with
$m_U=|U|>3M/4\ge M/2$.
\end{revision}

Since $U\subseteq A$ and the red edge density on $A$ is less than
$p$, the red edge density on $U$ satisfies
\[
    \frac{e_{\mathrm{red}}(U)}{\binom{m_U}{2}}
    \le \frac{e_{\mathrm{red}}(A)}{\binom{m_U}{2}}
    < p\frac{\binom{M}{2}}{\binom{m_U}{2}}
    \le \frac{4p(M-1)}{M-2}
    \le 5p,
\]
where the last two inequalities follow from \rev{$m_U\ge M/2$} and
$M\ge 6$, respectively.
Hence the blue edge density on $U$ is at least $1-5p\ge p$. Since $|U|\ge N/16$, Lemma~\ref{lem:embedding} with parameter $p$
gives a blue copy of $S$ in $U$. Let $x$ be the image of $x_0$. \rev{Since $Y\cap U=\emptyset$ and every edge from $Y$ to $U$ is
blue, the blue clique on $Y\cup\{x\}$ meets this copy of $S$ only at
$x$. Their union contains a blue copy of $H$.} \rev{This proves $r(H)\le N$.}
\rev{Since $p=1/(100k)$, our choice of $N$ gives $N=O(tkL)$
with an absolute implied constant.}
\end{proof}

\begin{proof}[\bf Proof of Theorem~\ref{thm:main}]
\begin{revision}
Given a sufficiently large integer $n$, put
\[
 k=\left\lfloor\frac{\log n}{20}\right\rfloor,\qquad
 p=\frac{1}{100k},\qquad L=L(p),\qquad h_L=1+101(L-1),
\]
where $L$ is supplied by Lemma~\ref{lem:embedding}. Since
$\log(2/p)=\log(200k)$, we have
\begin{equation}\label{eq:length}
 L=O(\log k\,\log\log k),\qquad L\le h_L\le101L=o(k).
\end{equation}
To make the order in~\eqref{eq:order} equal to $n$, set
\[
 t=8\left\lfloor\frac{n-k+1}{8h_L}\right\rfloor,
 \qquad s=n-h_Lt+1.
\]
Then $8\mid t$ and $0\le s-k=n-k+1-h_Lt<8h_L$. By~\eqref{eq:length},
$k\le s\le2k$ for large $k$. Moreover, $n\ge2^{20k}$ and $h_L\le k$
for large $k$, so
\[
 t\ge\frac{n-k+1}{h_L}-8
 \ge\frac{2^{20k}-k+1}{k}-8\ge2^{9k}.
\]
The graph $H$ in the construction is therefore defined. It is connected,
has precisely $n$ vertices, and satisfies~\eqref{eq:structure}.

Since $H$ is connected and $\chi(H)=s$, the colouring with $s-1$
red cliques of order $n-1$ described in Section~\ref{sec:intro} gives
the lower bound below. Proposition~\ref{prop:ramsey-bounds} gives
the upper bound.
\[
 (s-1)(n-1)<r(H)\le C_1tkL\le C_1kn,
\]
where $tL\le th_L=n-s+1\le n$. Since $k=\Theta(\log n)$ and
$k\le s\le2k$, it follows that $r(H)=\Theta(n\log n)$.

Finally, dividing the two bounds in Proposition~\ref{prop:ramsey-bounds}
and using~\eqref{eq:length}, we obtain
\[
 \frac{r(H^+)}{r(H)}
 \ge \frac{c_1}{C_1}\,\frac{k}{L\log k}
 \ge c_2\,\frac{k}{(\log k)^2\log\log k}
\]
for an absolute constant $c_2>0$. Since $k=\Theta(\log n)$, we have
$\log k=\Theta(\log\log n)$ and
$\log\log k=\Theta(\log\log\log n)$. Taking $c$ small enough for
both lower bounds proves~\eqref{eq:main}.\qedhere
\end{revision}
\end{proof}

\section{Concluding remarks}\label{sec:end}
Together with Wigderson's lower bound~\cite{wig},
Theorem~\ref{thm:upper} shows that
$c\log n\le f(n)\le C\log n\,\log\log n$
for some absolute constants $c,C>0$ and all sufficiently large $n$.
We conjecture that the lower bound is tight up to a constant factor.

\begin{conj}\label{conj:logarithmic}
$f(n)=\Theta(\log n)$.
\end{conj}

\begin{revision}
We first give a degree condition under which the upper bound in
Conjecture~\ref{conj:logarithmic} holds. Write $d=\degen(H)$,
$\Delta=\Delta(H)$ and $q=r(H^+)/r(H)$, where $|V(H)|=n\ge2$.
Let $A_0$ be as in Corollary~\ref{cor:layers}.
For $d<A_0\log(n+1)$ we have $q=O(\log n)$ by
Theorem~\ref{thm:wig}(i) and the edgeless case in the proof of
Theorem~\ref{thm:upper}. For $d\ge A_0\log(n+1)$, use two layers in $H^+$,
the first consisting only of the apex and the second of $V(H)$.
Then $D=\Delta+1$ suffices in~\eqref{eq:layers}.
Corollary~\ref{cor:layers} therefore gives
\begin{equation}\label{eq:two-layer}
 q=O\!\left(\frac{\Delta}{d}\log\frac{2\Delta}{d}\right)
 \qquad\text{if }d\ge A_0\log(n+1).
\end{equation}
Here we used $2(\Delta+1)/d\le4\Delta/d$ and $\Delta\ge d\ge1$.
This use of the apex is closely related to the treatment of exceptional
vertices in the proof of~\cite[Theorem~1.10]{ds}.

For every fixed $B\ge1$, the two cases together imply
\begin{equation}\label{eq:det}
 \Delta\le B\max\{d,\log n\}
 \quad\Longrightarrow\quad q\le C_B\log n
\end{equation}
for a constant $C_B$ depending only on $B$. We apply this implication
to a uniformly chosen graph with a prescribed number of edges.
\end{revision}

\begin{proposition}\label{prop:fixed-edge-count}
There is an absolute constant $C>0$ such that the following
holds for all sufficiently large $n$. For any integer
$0\le m\le\binom{n}{2}$, let $H$ be chosen uniformly at random
from all graphs on $[n]$ with exactly $m$ edges. Then
\[
    \Pr\left(\frac{r(H^+)}{r(H)}\le C\log n\right)
    \ge 1-\frac1n.
\]
\end{proposition}

\begin{proof}
\begin{revision}
Choose $H$ uniformly from the graphs on $[n]$ with $m$ edges and
write $d=\degen(H)$.
Put $a=\max\{\log n,m/n\}$, $k=\lceil16a\rceil$ and
$M=\binom n2$. If $k>n-1$ or $k>m$, then $\Delta(H)<k$ for every such graph.
Otherwise any $k$ specified edges occur together with probability
\[
 \frac{\binom{M-k}{m-k}}{\binom M m}
 =\prod_{i=0}^{k-1}\frac{m-i}{M-i}\le (m/M)^k.
\]
Taking a union bound over vertices and choices of incident edges gives
\begin{align*}
 \Pr(\Delta(H)\ge k)
 &\le n\binom{n-1}{k}(m/M)^k
 \le n\left(\frac{2\mathrm e\,m}{kn}\right)^k\\
 &\le n(\mathrm e/8)^k\le 1/n,
\end{align*}
where $\binom{n-1}{k}\le(\mathrm e(n-1)/k)^k$, $k\ge16m/n$
and $k\ge16\log n$.
Since deleting successive vertices of degree at most $d$ counts each
edge once, $m\le dn$. Thus on the event $\Delta(H)<k$,
\[
 \Delta(H)\le\lceil16a\rceil-1<16a\le16\max\{d,\log n\}.
\]
Applying~\eqref{eq:det} with $B=16$ proves the proposition.\qedhere
\end{revision}
\end{proof}

\rev{Conditional on its number of edges, a graph $H\sim G(n,p)$
is uniform on the corresponding set of labelled graphs. Averaging
Proposition~\ref{prop:fixed-edge-count} over this number therefore gives
the same probability bound $1-1/n$ for every $p=p(n)\in[0,1]$.
This statement concerns a randomly chosen base graph and its cone.
Wigderson's Conjecture~6.3 in~\cite{wig} concerns the proportion of
vertex deletions in each fixed graph.}

\begin{revision}
For graphs of large degeneracy,~\eqref{eq:two-layer} also permits
the ratio $\Delta/d$ to grow with $n$. Indeed, if
$1\le\Delta/d\le B\log n/\log\log n$, then
$\log(2\Delta/d)=O_B(\log\log n)$. Together with the small-degeneracy
case, this gives the following consequence.
\end{revision}
\Needspace{7\baselineskip}
\begin{corollary}\label{cor:bounded-degree-ratio}
\begin{revision}
For every fixed $B>0$ there is a constant $C_B>0$ such that every
graph $H$ on $n\ge4$ vertices with
\[
 \Delta(H)\le B\,\degen(H)\,\frac{\log n}{\log\log n}
\]
satisfies $r(H^+)/r(H)\le C_B\log n$.
\end{revision}
\end{corollary}

\begin{revision}
In particular, Corollary~\ref{cor:bounded-degree-ratio} applies to
regular graphs and, more generally, to graphs with
$\Delta(H)=O(\degen(H))$. For this latter class,
\eqref{eq:two-layer} gives a constant bound once
$\degen(H)\ge A_0\log(n+1)$. In the construction for Theorem~\ref{thm:main} we have
$\Delta(H)=\degen(H)+1$ and $\degen(H)=\Theta(\log n)$, yet the
ratios tend to infinity. Consequently, the threshold $A_0\log(n+1)$
in~\eqref{eq:two-layer} cannot be replaced by a function of order
$o(\log n)$, even for graphs with $\Delta(H)=\degen(H)+1$.

For general graphs, the factor $\log\log n$ in Theorem~\ref{thm:upper}
arises when we invert the estimate for $q/\log q$ in
Corollary~\ref{cor:layers}. On the construction side, the two factors
in the denominator $L\log k$ come from the length of the replacement
paths and the order of the triangle-free graph, respectively.
It would be interesting to determine whether $\fconn(n)=\Omega(\log n)$.
An affirmative answer together with Conjecture~\ref{conj:logarithmic}
would give $\fconn(n)=\Theta(f(n))$.
\end{revision}


\end{document}